\documentclass[11pt,a4paper]{article}
\usepackage[margin=25mm]{geometry}
\usepackage{iftex}
\ifPDFTeX
  \usepackage[T1]{fontenc}
  \usepackage[utf8]{inputenc}
\else
  \usepackage{fontspec}
\fi
\usepackage[english]{babel}
\usepackage{amsmath,amssymb,amsthm}
\usepackage{titlesec}
\titleformat{\section}[block]{\normalfont\bfseries\centering}{\thesection.}{0.5em}{}
\titlespacing*{\section}{0pt}{2ex plus .5ex minus .3ex}{1ex}
\titleformat{\subsection}[hang]{\normalfont\itshape}{}{0pt}{}
\titlespacing*{\subsection}{0pt}{1.2ex plus .3ex}{.4ex}
\usepackage[hidelinks]{hyperref}
\newtheorem{theorem}{Theorem}
\newtheorem{lemma}{Lemma}[section]
\newtheorem{proposition}{Proposition}[section]

\DeclareMathOperator{\Hull}{Hull}
\DeclareMathOperator{\conv}{conv}

\newcommand{\R}{\mathbb R}
\newcommand{\Z}{\mathbb Z}

\newcommand{\CBB}{\mathrm{CBB}}
\newcommand{\ip}[2]{\langle #1,#2\rangle}
\numberwithin{equation}{section}
\begin{document}
\setlength{\abovedisplayskip}{7pt plus 2pt minus 2pt}
\setlength{\belowdisplayskip}{7pt plus 2pt minus 2pt}
\setlength{\abovedisplayshortskip}{3pt plus 2pt}
\setlength{\belowdisplayshortskip}{5pt plus 2pt minus 2pt}

\begin{center}
{\large\bfseries Convex hulls in polyhedral spaces}

\medskip
P.~A.~Vorobeva and N.~D.~Lebedeva
\end{center}

\begin{quote}\small
\noindent\textbf{Abstract.} We construct a compact three-dimensional Euclidean polyhedral Alexandrov space of nonnegative curvature in which the closed convex hull of two points is not polyhedral. Moreover, its Hausdorff distance from the class of all closed convex polyhedral subsets of the ambient space is positive. In a complete flat manifold, the closed convex hull of every finite set is polyhedral if and only if the holonomy group is finite. The same condition characterizes those manifolds in which every compact convex body admits polyhedral approximations. We also give a negative answer to a question of Lytchak and Petrunin about points of rank at most one in the closure of a convex hull.
\end{quote}

\section{Introduction}

In Euclidean space, convex polytopes are precisely the convex hulls of finite sets. Lytchak and Petrunin \cite[Corollaries 1.2 and 1.4]{lytchakpetrunin} showed that for a generic Riemannian metric the convex hull of three points that do not lie on a common geodesic is full-dimensional, however large the dimension of the manifold. Such a hull need not be closed. We study when convex hulls of finite sets in polyhedral spaces are themselves polyhedral.

In our previous paper \cite{boundary} we proved that the boundary of a polyhedral Alexandrov space inherits the lower curvature bound. If the hulls above were polyhedral, the same assertion for compact full-dimensional strongly convex bodies in such spaces without boundary would follow easily. One could approximate the body by the hulls of finite nets and use the convergence of the intrinsic metrics on the boundaries \cite[Theorem 6.4]{dengkapovitch}, \cite[Theorem 1.2]{petrunin}. We show that such an approximation is not always possible.

A subset of a geodesic metric space is \emph{weakly geodesically convex} if it contains at least one minimizing geodesic in the ambient space between any two of its points. It is \emph{strongly geodesically convex} if it contains every such geodesic. For $E\subset X$, set
$$
\Hull_X(E)=\bigcap\{C\subset X:\ C\text{ is closed and strongly convex, and }E\subset C\}.
$$
Throughout, the hull of a set will mean $\Hull_X(E)$. The intrinsic metric on a weakly convex set agrees with the restriction of the metric of $X$.

A finite Euclidean polyhedral space is a length space obtained by gluing finitely many Euclidean simplices along faces. Polyhedrality of a hull is understood with respect to its intrinsic metric. We write $d_H$ for the Hausdorff distance in the ambient space.

\begin{theorem}\label{thm:counter}
There exist a compact three-dimensional Euclidean polyhedral space $P\in\CBB(0)$ without boundary, homeomorphic to $\mathbb{RP}^3$, and two points $a,q\in P$ whose hull $C=\Hull_P\{a,q\}$ has nonempty interior and is not polyhedral. Moreover, $C$ is isometric to a twisted cylinder of radius $r>0$. The Hausdorff distance from $C$ to the class of all nonempty closed weakly convex polyhedral subsets of $P$ is $r$. The unique nearest set is the core circle of the cylinder.
\end{theorem}

Two minimizing geodesics joining $a$ and $q$ form a loop with irrational rotational holonomy. Going once around the loop rotates the cross section in the covering space. Thus a closed convex cross section invariant under this rotation contains the whole disk as soon as it contains one point of the bounding circle. For flat manifolds we obtain the following criterion.

\begin{theorem}\label{thm:torus}
Let $M$ be a complete connected flat manifold without boundary. The hull of every nonempty finite subset of $M$ is compact. The following conditions are equivalent.
\begin{enumerate}\setlength{\itemsep}{0pt}\setlength{\parsep}{0pt}
\item The holonomy group of $M$ is finite.
\item The hull of every nonempty finite subset of $M$ is polyhedral.
\item The hull of any two points in $M$ is polyhedral.
\item Every compact full-dimensional strongly convex body in $M$ is a Hausdorff limit of nonempty closed weakly convex polyhedral subsets of $M$.
\end{enumerate}
Under these conditions, every hull of a finite set is isometric to a space of the form
$$ (Q\times T_0)/\Phi, $$
where $Q$ is a compact convex Euclidean polytope, $T_0$ is a flat torus, and $\Phi$ is a finite group of isometries of the product preserving the splitting into factors. Either factor may be a point. If $M$ is a flat torus, we may take $\Phi=\{1\}$.
\end{theorem}

By Bieberbach's theorem, the holonomy group of a compact flat manifold is finite. Thus the convex hull of every finite set in such a manifold is polyhedral.

Looking at convex hulls in the universal cover also gives a negative answer to a question of Lytchak and Petrunin \cite[Question B.2]{lytchakpetrunin}. Points of rank one in the closure of the convex hull of three points need not lie on minimizing geodesics joining the original points, even when all three minimizing geodesics are unique. We give a counterexample on a flat two-torus at the end of \S5.

\section{The twisted cylinder}

For $r\ge0$, $L>0$, and a rotation $Q$ of the plane $\R^2$, set
$$ W_r=(D_r^2\times\R)/\langle T\rangle,\qquad T(w,s)=(Qw,s+L), $$
where $D_r^2$ is the closed Euclidean disk of radius $r$. For $r\le R$, the quotient $W_r$ is naturally isometric to the subset $\{\rho\le r\}$ of $W_R$, where $\rho$ denotes distance to the core circle. We call a rotation through an angle $\alpha$ \emph{irrational} if $\alpha/\pi$ is irrational.

\begin{lemma}\label{lem:tube}
Let $Z_R$ be a closed subset of a geodesic space $X$. Suppose that $Z_R$, equipped with its intrinsic metric, is isometric to $W_R$. Write $Z_r$ for the image of $W_r$ under this isometry. Suppose that the image of $\{\rho<R\}$ is open in $X$ and that $R>L/4$. Then for all sufficiently small $r>0$ the tube $Z_r$ is strongly convex in $X$.
\end{lemma}

\begin{proof}
Minimizing geodesics with endpoints in $Z_r$ have length at most $L/2+2r$. A geodesic leaving $Z_R$ must cross the layer $r\le\rho\le R$ both on its way out and on its way back, covering a total distance of at least $2(R-r)$ in the intrinsic metric of $Z_R$. Thus for sufficiently small $r$ all such geodesics stay in $Z_R$. Strong convexity of $Z_r$ in $Z_R$ follows from convexity of the Euclidean cylinder.
\end{proof}

\begin{lemma}\label{lem:rigidity}
Let $Z_b$ be a closed strongly convex subset of a geodesic metric space $X$ isometric to $W_b$. Suppose that a closed weakly convex set $C\subset Z_b$ contains a loop with a lift joining $x$ to $T^mx$ for some $m\ne0$. Then the component of the preimage of $C$ containing $x$ has the form $F\times\R$, where $F\subset D_b^2$ is closed, convex, and invariant under $Q^m$. If the rotation is irrational, then $C=Z_h$ for some $0\le h\le b$.
\end{lemma}

\begin{proof}
Let $K$ be the component of the preimage of $C$ containing $x$. By strong convexity of $Z_b$, whenever $|u-v|<L/2$ the chord $[u,v]$ projects to a unique minimizing geodesic. Indeed, the distance from $u$ to any other lift of the second endpoint is at least $L-|u-v|>|u-v|$. Weak convexity of $C$ implies local convexity of $K$, hence convexity by the Tietze--Nakajima theorem \cite[Theorem 1]{tietze}.

Lifting the loop gives $T^mK=K$. For $u\in K$, the segments $[u,T^{km}u]$ converge as $k\to\pm\infty$ to the two rays from $u$ parallel to the axis. Thus $K=F\times\R$, where $F$ is closed, convex, and invariant under $Q^m$. If the rotation is irrational, $F$ is a disk centered at the origin, possibly a single point. Lifting minimizing geodesics in $C$ shows that $K$ projects onto all of $C$.
\end{proof}

\begin{lemma}\label{lem:hull}
Let $Z_b$ be a closed strongly convex tube in $X$ isometric to $W_b$.
\begin{enumerate}\setlength{\itemsep}{0pt}\setlength{\parsep}{0pt}
\item For $0<r\le b$ and a unit vector $e\in\R^2$, the hull of the points
$$ a=[(re,0)],\qquad q=[(0,L/2)] $$
is the image of $F\times\R$, where
$$ F=\overline{\conv}\bigl(\{0\}\cup\{rQ^ke:k\in\Z\}\bigr). $$
In particular, if the rotation is irrational, the hull is $Z_r$. If the rotation has order $m\ge3$, the hull is the quotient of a prism over a regular $m$-gon by a screw motion.
\item Suppose that the rotation is irrational and $0<r<b$. If $Z_r$ lies in the interior of $Z_b$ relative to $X$, then every nonempty closed weakly convex set $C'\subset X$ sufficiently close to $Z_r$ in Hausdorff distance has the form $Z_h$ with $h>0$. If the image of $\{\rho<b\}$ is open in $X$, then for all sufficiently small $r>0$ the inequality $d_H(C',Z_r)\le r$ alone implies that $C'=Z_h$ for some $h\ge0$.
\end{enumerate}
\end{lemma}

\begin{proof}
1. The image of $F\times\R$ is closed, strongly convex, and contains $a,q$, since $F$ is convex and invariant under $Q$. The two segments of the broken line
$$ (re,0)\;\longrightarrow\;(0,L/2)\;\longrightarrow\;(rQe,L) $$
project to two minimizing geodesics joining $a$ and $q$. By Lemma~\ref{lem:rigidity}, the component of the preimage of the hull containing this broken line has the form $F'\times\R$, where $F'$ is closed, convex, invariant under $Q$, and contains $0$ and $re$. Hence $F\subset F'$.

2. For sufficiently close sets we have $C'\subset Z_b$, since $Z_r$ is compact and lies in the interior of $Z_b$. If the image of $\{\rho<b\}$ is open and $2r<b$, it suffices to assume $d_H(C',Z_r)\le r$, since leaving $Z_b$ from a point of $Z_r$ requires traveling a distance of at least $b-r$.

Choose lifts $x_0,x_1,x_2$ of points of $C'$ close to $(0,iL/3)$ for $i=0,1,2$, respectively, and set $x_3=Tx_0$. For small perturbations of the points on the axis, the three chords $[x_i,x_{i+1}]$ have length less than $L/2$. If $d_H(C',Z_r)\le r$, it suffices that $L/3+2r<L/2$. Their projections are the unique minimizing geodesics between their endpoints in $X$. They lie in $C'$ and form a loop winding once around the cylinder. By Lemma~\ref{lem:rigidity}, $C'=Z_h$. If $d_H(C',Z_r)<r$, then $h>0$ since $d_H(Z_0,Z_r)=r$.
\end{proof}

For an irrational rotation, the ordinary strong convex hull (without taking the closure) of the points $a,q$ in Lemma~\ref{lem:hull} is $\{\rho<r\}\cup\{a\}$. Indeed, this set is strongly convex by strict convexity of the transverse disk. Conversely, consider the component of the preimage of the ordinary hull containing the lifted broken line from the proof of the lemma. Its closure is convex by the Tietze--Nakajima theorem and equals $D_r^2\times\R$ by the same argument as above. Any point of the open cylinder lies inside a small tetrahedron of diameter less than $L/2$ with vertices in this component. The component contains the entire tetrahedron since it contains the short chords joining its points.

For $r>0$ the twisted cylinder $W_r$ is not polyhedral. In a polyhedral space the relative interior of a boundary facet is locally convex, whereas no open patch of the boundary of $W_r$ is locally convex in the cylinder, since transverse chords pass through its interior. Yet the boundary itself, with its intrinsic metric, is the flat torus
$$ \partial W_r\cong\R^2/\langle(2\pi r,0),(r\alpha,L)\rangle. $$

For an irrational rotation, moving $q$ slightly along the axis in Lemma~\ref{lem:hull} makes the minimizing geodesic between $a$ and $q$ unique. The hull shrinks from a three-dimensional body to a segment.

\section{A polyhedral realization}

P.~A.~Vorobeva gave this example and its proof in her undergraduate thesis \cite[\S5, pp.~12--14]{vorobeva}.

For $r>0$, let $F\subset\R^2$ be a regular polygon centered at the origin and containing the disk $D_r^2$, and let $Q$ be an irrational rotation. Identify the bases of the polytope\nopagebreak
$$ \conv\bigl((F\times\{0\})\cup(QF\times\{L\})\bigr) $$
by the screw motion $T$.

A cover of the resulting space consists of successive images of the polytope under the screw motion and contains the cylinder $D_r^2\times\R$. If the endpoints of a lifted path lie in the cylinder, so does the chord joining them. Thus every minimizing geodesic with endpoints in the image of the cylinder lifts to such a chord. The image is strongly convex and isometric to $W_r$. By Lemma~\ref{lem:hull}, it is the hull of two points.

For an irrational rotation both dihedral angles at each pair of edges to be identified exceed $\pi/2$. Indeed, the rotated polygon extends beyond every line containing a side of the original polygon, and conversely. Gluing therefore produces edges with dihedral angles greater than $\pi$, so the space has no lower curvature bound in the sense of Alexandrov.

\section{A compact space of nonnegative curvature}

To apply Lemma~\ref{lem:tube}, we need a closed local geodesic with irrational rotational holonomy and an embedded flat tube of radius greater than a quarter of its length. We construct it as a billiard trajectory in a tetrahedron, then double the tetrahedron and take the quotient by a symmetry. Passing to the quotient shortens the core circle by a factor of four while preserving the radius of the tube. A regular tetrahedron will do. Its four-bounce billiard trajectory and the corresponding tube with irrational holonomy are known \cite[\S\S6.1, 8]{bedaride}, \cite[example following Theorem 3.7]{billiards}. We need to check that the tube is embedded in the double and estimate its radius.

\subsection*{The billiard trajectory}
Set
$$ A(x,y,z)=(y,-x,-z),\qquad p_0=(-1,0,-t),\quad t>0. $$
The points $p_i=A^ip_0$ form a skew quadrilateral. Write $d_i=p_{i+1}-p_i$, with indices taken modulo four. All four sides have length $L=\sqrt{2+4t^2}$.
To make the quadrilateral a billiard trajectory, draw through $p_i$ the plane with outward normal $n_i=(d_{i-1}-d_i)/2$. Then
$$ n_0=(-1,0,-2t),\qquad n_i=A^in_0. $$
These planes bound the tetrahedron
$$ K_t=\{x\in\R^3:\ip{n_i}{x}\le 1+2t^2,\quad i=0,1,2,3\}. $$
The normals span $\R^3$ and sum to zero. Each $p_i$ lies in the relative interior of the face $F_i$ with normal $n_i$. The reflection law holds by construction since $|d_{i-1}|=|d_i|$.

\subsection*{Doubling and taking the quotient}
In the double $Y=D(K_t)$, the broken line whose edges lie alternately in the two copies $K_t^+$ and $K_t^-$ becomes a closed local geodesic. The isometry
$$ G(x,\pm)=(Ax,\mp) $$
shifts it by one edge. In the quotient $P=Y/\langle G\rangle$ the resulting circle has length $L$.

By the gluing theorem \cite[Theorem 2.1]{petrunin} and the theorem on quotients by isometric actions \cite[Corollary 8.34]{akp}, the space $P$ has nonnegative curvature. It is compact and polyhedral, as one sees by taking an invariant barycentric subdivision of the doubled tetrahedron.

Identifying $K_t$ radially with a ball and its double with the sphere $\mathbb S^3\subset\mathbb C^2$, we obtain the following action of $G$:
$$ (z_1,z_2)\mapsto(-iz_1,-z_2). $$
Doubling the argument of the first coordinate identifies the quotient by $G^2$ with $\mathbb S^3$. The remaining involution becomes the antipodal map, so $P$ is homeomorphic to $\mathbb{RP}^3$ and has no boundary.

\subsection*{The radius of the tube}
Let $\ell_i$ be the line containing the edge $[p_i,p_{i+1}]$. Take $0<t\le1/2$ and $R=1/2$. Then $L<2$, so $R>L/4$. From the cylinder of radius $R$ about $\ell_0$, cut out the block $C_0$ between the planes of the faces $F_0,F_1$.

The absolute values of the cosines of the angles between the normals to these faces and the axis are both equal to
$$ \frac{\sqrt{1+4t^2}}{\sqrt{2+4t^2}}>\frac1{\sqrt2}. $$
Thus along each generator the ends of the block are displaced from the transverse planes through $p_0,p_1$ by less than $R$. In particular, the ends are disjoint since $L>2R$, and the block lies in the $2R$-neighborhood of the segment $[p_0,p_1]$. Substituting its endpoints into the equations of the other two face planes gives a distance of $\sqrt{1+4t^2}>2R$ from the segment to each plane. Hence $C_0$ lies entirely in the tetrahedron, misses the other two faces, and has its ends in the relative interiors of $F_0,F_1$.

Set $C_i=A^iC_0$. The lines $\ell_0,\ell_2$ lie in the parallel planes $x-y=\pm1$, so opposite blocks are disjoint since $2R<\sqrt2$. Place the even-numbered blocks in one copy of the tetrahedron and the odd-numbered blocks in the other. By the reflection law, adjacent blocks glue along matching elliptical sections and unfold into a cylinder. This gives an embedded flat tube on which $G$ acts freely, since opposite blocks are disjoint. Its image $Z_R$ in $P$ is closed, and the image of the open cylinder is open.

\subsection*{Holonomy}
Let $\sigma_1$ denote reflection in the plane of the face $F_1$. Unfolding $C_1$ across this face gives the image of $C_0$ under the isometry $B=\sigma_1 A$. This isometry takes $p_0$ to $p_1$ and preserves the vector $d_0$ by the reflection law. Thus it is a screw motion with axis $\ell_0$ and axial displacement $L$.

The blocks $B^kC_0$, $k\in\Z$, fill the cylinder of radius $R$ in succession. Adjacent ends coincide and the axial displacement is $L$. Since $B$ agrees with $A$ on the lower end of $C_0$, the tube $Z_R$ with its intrinsic metric is isometric to the quotient of the cylinder by $B$.

The linear part of $B$ is $\bigl(I-2n_1n_1^{\mathsf T}/|n_1|^2\bigr)A$. Its trace is $-1+8t^2/(1+4t^2)$. Thus the rotation angle $\alpha$ satisfies
$$ 1+2\cos\alpha=-1+\frac{8t^2}{1+4t^2},\qquad
\cos\alpha=-\frac1{1+4t^2}. $$
Take $t=1/(2\sqrt2)$. Then $|n_i|^2=3/2$ and $\ip{n_i}{n_j}=-1/2$ for $i\ne j$, so $K_t$ is a regular tetrahedron. Moreover, $\cos\alpha=-2/3$. The ratio $\alpha/\pi$ is irrational, for otherwise $2\cos\alpha$ would be a rational algebraic integer and hence an integer.

\begin{proof}[Proof of Theorem~\ref{thm:counter}]
By Lemma~\ref{lem:tube}, the tube $Z_b$ for sufficiently small $b>0$ is strongly convex in $P$. For sufficiently small $r>0$, Lemma~\ref{lem:hull} shows that $Z_r$ is the hull of two points and that every nonempty closed weakly convex set at Hausdorff distance at most $r$ from it has the form $Z_h$. Of these sets only the core circle $Z_0$ is polyhedral. It is strongly convex and $d_H(Z_0,Z_r)=r$.
\end{proof}

\section{Complete flat manifolds}

\begin{proof}[Finite holonomy]
Let $C=\Hull_M(S)$, where $S\subset M$ is finite and nonempty. Write $M=\R^n/\Gamma$. The holonomy group of $M$ consists of the linear parts of elements of $\Gamma$. Thus under our assumption the translation subgroup $\Lambda$ has finite index in $\Gamma$.

Let $K$ be a component of the preimage of $C$ under the projection $\pi:\R^n\to M$. As in Lemma~\ref{lem:rigidity}, the Tietze--Nakajima theorem implies that $K$ is convex, and lifting minimizing geodesics gives $\pi K=C$.

In $K$ choose one lift $a_i$ of each point of $S$. Let $H$ be the stabilizer of $K$ in $\Gamma$. Consider the convex hull of all lifts of points of $S$ lying in $K$:
$$ K_0=\conv\{ha_i:\ h\in H,\ 1\le i\le |S|\}\subset K. $$

Set
$$ H_0=H\cap\Lambda,\qquad V=\operatorname{span}_{\R} H_0, $$
identifying translations with their vectors. The subgroup $H_0$ is a full lattice in $V$, and the convex hull of each of its orbits is an affine subspace parallel to $V$. Since $\Phi=H/H_0$ is finite, $K_0$ is the convex hull of finitely many such subspaces. Hence $K_0=Q+V$ for a compact convex polytope $Q\subset V^\perp$, and
$$ K_0/H_0\cong Q\times(V/H_0). $$

The image of $K_0$ in $M$ is compact and strongly convex. Indeed, any minimizing geodesic joining the images of $u,v\in K_0$ lifts from $u$ to a segment $[u,gv]\subset K$ with $g\in\Gamma$. Since $gv\in K\cap gK$, we have $g\in H$, so the entire segment lies in $K_0$. Thus $\pi K_0=C$ by the definition of the hull.

The same argument gives the isometries
$$ C\cong K_0/H\cong (Q\times(V/H_0))/\Phi. $$
Since $H_0$ is normal in $H$, the action of $\Phi$ preserves the product splitting. In particular, $C$ is polyhedral as a finite quotient of the product of a polytope and a flat torus. If $\Gamma=\Lambda$, the group $\Phi$ is trivial.
\end{proof}

To ensure that the hull contains the entire soul of a flat manifold, it suffices to include the endpoints of a diameter of the soul.

\begin{lemma}\label{lem:diam}
If $\Sigma$ is a compact connected flat manifold without boundary and $d_\Sigma(p,q)=\operatorname{diam}\Sigma$, then $\Hull_\Sigma\{p,q\}=\Sigma$.
\end{lemma}

\begin{proof}
Write $\Sigma=U/\Gamma$, where $U$ is a Euclidean space. Every lift $x$ of $p$ lies in the interior of the convex hull of the nearest lifts of $q$. Otherwise, moving $x$ slightly in a direction $v\ne0$ satisfying $\ip{v}{y-x}\le0$ for every nearest lift $y$ would increase the distance to the discrete orbit of lifts of $q$, contrary to the choice of $p,q$. The same holds with $p$ and $q$ interchanged.

Let $E$ be the set of lifts of $p,q$ in a single convex component $K$ of the preimage of the hull. For each lift in $E$, the set also contains all nearest lifts of the other point. Thus $E+B_\delta(0)\subset\conv E$ for some $\delta>0$, which can be chosen uniformly by deck symmetry. Taking convex hulls gives $\conv E+B_\delta(0)\subset\conv E$, whence $K\supset\conv E=U$.
\end{proof}

\begin{proof}[Compactness of hulls and the implication $3\Rightarrow1$]
By the Cheeger--Gromoll theorem \cite{soul}, $M$ has a compact soul $\Sigma$ (if $M$ is compact, take $\Sigma=M$). Its full preimage is a single affine subspace $U$, since the soul is totally geodesic and its inclusion induces an isomorphism of fundamental groups. Choosing the origin in this subspace, we obtain
$$ M=(U\times N)/\Gamma,\qquad \Sigma=U/\Gamma, $$
where $N=U^\perp$ and $g(x,w)=(gx,\rho(g)w)$ with $\rho(g)\in O(N)$. The images of $U\times\overline B_R(0)$ are compact strongly convex sets exhausting $M$. Hence the hulls of finite sets are compact.

If the holonomy group of $M$ is infinite, then $\rho(\Gamma)$ is infinite by Bieberbach's theorem applied to $\Sigma$. Choose $w\in N$ with infinite orbit. Let $p,q\in\Sigma$ realize the diameter of the soul, and let $x,y\in U$ be lifts of these points. We claim that the hull of $a=[(x,w)]$ and $b=[(y,0)]$ is the image of $U\times F$, where
$$ F=\overline{\conv}\bigl(\{0\}\cup\rho(\Gamma)w\bigr). $$

The component $K$ of the preimage of the hull containing $(x,w)$ also contains all lifts of $b$ nearest to $(x,w)$. These are precisely the points $(y',0)$ for which the distance from $x$ to the lift $y'$ of $q$ is minimal. By the proof of Lemma~\ref{lem:diam}, their convex hull contains $(x,0)$. Hence the hull contains $p,q$ and therefore, by the lemma, the entire soul $\Sigma$.

Now $K$ contains $U\times\{0\}$ and is therefore invariant under $\Gamma$. As in Lemma~\ref{lem:rigidity}, through each of its points $K$ contains an affine subspace parallel to $U$. Hence $K\supset U\times F$. The reverse inclusion follows from strong convexity of the image of $U\times F$.

If the hull were polyhedral, its triangulation would lift to a locally finite rectilinear triangulation of $U\times F$. Intersecting it with the compact slice $\{x\}\times F$ would show that $F$ is a polytope. Yet every point of the infinite orbit $\rho(\Gamma)w$ is an extreme point of $F$, since the orbit lies on the sphere of radius $|w|$ and $F$ lies in the corresponding ball. The implication $2\Rightarrow3$ is immediate.
\end{proof}

\begin{proof}[Equivalence of conditions 1 and 4]
Under condition 1 it suffices to approximate the body by hulls of finite nets.

Suppose that the holonomy group is infinite. In the notation of the preceding proof, set $D_r=\pi(U\times\overline B_r(0))$, where $\pi:\R^n\to M$ is the projection. Compactness of the soul gives
$$ \delta=\inf_{x\in U,\;g\in\Gamma\setminus\{1\}}|x-gx|>0. $$
Choose $0<r<\delta/4$. We claim that $d_H(C',D_r)\ge r$ for every nonempty closed weakly convex polyhedral subset $C'\subset M$.

Suppose, to the contrary, that $d_H(C',D_r)<r$. Every open ball of radius $r$ centered at $(x,0)$, $x\in U$, meets $\pi^{-1}C'$. All points of this intersection lie in the same component of the preimage. Indeed, for any two such points $u,v$ we have $|u-v|<2r$, whereas $|u-gv|>\delta-2r>2r$ for $g\ne1$. Thus the chord $[u,v]$ projects to a unique minimizing geodesic and lies in the preimage of $C'$. The choice of component is locally constant in $x$ and, by connectedness of $U$, independent of $x$. This component is invariant under $\Gamma$ and projects onto all of $C'$ by lifting minimizing geodesics. Hence it coincides with the full preimage $K=\pi^{-1}C'$. As before, $K$ is convex by the Tietze--Nakajima theorem.

The set $K$ contains points at distance less than $r$ from every point of $U\times\{0\}$. Fix any point of $K$ and join it to such points tending to infinity in each direction parallel to the soul. Passing to the limit gives $K=U\times F$. As in the preceding proof, $F\subset N$ is a compact polytope. The group $\rho(\Gamma)$ permutes its vertices. If $F$ were full-dimensional in $N$, this action would be faithful and the group would be finite. But for any proper affine subspace of $N$, some point of the ball $\overline B_r(0)$ is at distance at least $r$ from that subspace. Since $K$ is the full preimage of $C'$, the image of such a point at any fixed $x\in U$ has distance from $C'$ at least $r$, a contradiction.
\end{proof}

\subsection*{A question of Lytchak and Petrunin}

Lytchak and Petrunin \cite[Question B.2]{lytchakpetrunin} ask whether every point of rank at most one in the closure of the convex hull of $S$ in a Riemannian manifold lies on a minimizing geodesic joining two points of $S$. The rank is the dimension of the largest linear subspace of the tangent cone to the closure of the hull. The answer is negative even on a flat two-torus.

On the standard flat torus $\R^2/\Z^2$, take
$$ a=(0,0),\qquad b=(1/3,h),\qquad c=(2/3,h),\qquad 0<h<1/2. $$
Each pair of points is joined by a unique minimizing geodesic. Together the three geodesics form a loop that lifts to a path from $(0,0)$ to $(1,0)$ through $(1/3,h)$ and $(2/3,h)$.

Let $K$ be the component containing $(0,0)$ of the preimage of the ordinary strong convex hull, taken without closure. As in Lemma~\ref{lem:rigidity}, short chords joining points of $K$ lie in $K$. This property passes to the closure, which is therefore convex by the Tietze--Nakajima theorem. The lifted loop shows that $K$ is invariant under translation by $(1,0)$. Thus the closure of $K$ contains the strip $\R\times[0,h]$. The image of this strip is strongly convex, so the closure of the hull is the cylinder $(\R/\Z)\times[0,h]$. Every point on its lower boundary circle has rank one, yet only $a$ lies on one of the original minimizing geodesics.

\section{Remarks}

In a Euclidean polyhedral space of nonnegative curvature, every point has arbitrarily small compact strongly convex polyhedral neighborhoods \cite[Proposition 5.2]{boundary}. Our example leaves open the possibility of approximating convex bodies by polyhedral ones locally near each boundary point.

The obstruction is global. Locally, a twisted cylinder is indistinguishable from an ordinary Euclidean cylinder, yet by Lemma~\ref{lem:hull} every nearby closed convex body is a concentric tube. Different parts of the boundary cannot be deformed independently. Such variations of inner parallel bodies were constructed in \cite[\S6]{smoothable} under a positive lower bound on the strong base angles. Along the generators of the cylinder this bound is zero.

The cylinder does admit polyhedral approximations if we allow the ambient metric to vary.

\begin{proposition}\label{prop:pair}
Let $P$ and $C=\Hull_P\{a,q\}=Z_r$ be the space and the body constructed in \S4. There exist compact Euclidean polyhedral spaces $P_j\in\CBB(0)$, homeomorphisms $f_j:P\to P_j$ with bi-Lipschitz constants tending to one, and polyhedral hulls of pairs of points $C_j\subset P_j$ such that
$$ d_H(f_j(C),C_j)\to0. $$
\end{proposition}

\begin{proof}
Choose $t_j\to t$ so that the rotations $Q_j$ have finite orders $m_j\to\infty$. The strict inequalities for the tubes persist, so we may keep the radii $R,b,r$ fixed. By Lemma~\ref{lem:hull}, the hulls $C_j$ of the corresponding pairs of points in $P_j=P(t_j)$ are quotients of prisms over inscribed regular $m_j$-gons by screw motions. In particular, they are polyhedral.

The linear map
$$ (x,y,z)\mapsto\frac{1+2t_j^2}{1+2t^2}(x,y,tz/t_j) $$
takes $K_t$ onto $K_{t_j}$, commutes with $A$, and tends to the identity, inducing the required homeomorphisms $f_j$. Under these identifications the tubes converge in Hausdorff distance since the blocks depend continuously on the parameter. We have
$$ Z_{r\cos(\pi/m_j)}(t_j)\subset C_j\subset Z_r(t_j). $$
\end{proof}

\bigskip
\noindent\textbf{Acknowledgment.} Nina Lebedeva thanks Saint Petersburg 
State University for supporting this research (Pure ID~161726127, application ID~159547043).
The authors used GPT as a writing assistant to refine the English prose and assist with formatting.

\bigskip
\begingroup
\small\raggedright
\noindent\textit{Polina Vorobeva}, South Ural State University,\\
76 Lenin Avenue, Chelyabinsk, 454080, Russia\\
Email: \href{mailto:vpa12357@gmail.com}{\texttt{vpa12357@gmail.com}}\par
\medskip
\noindent\textit{Nina Lebedeva}, St.~Petersburg State University,\\
7/9 Universitetskaya nab., St.~Petersburg, 199034, Russia\\[2pt]
St.~Petersburg Department of V.~A.~Steklov Institute of Mathematics\\
of the Russian Academy of Sciences,\\
27 Fontanka nab., St.~Petersburg, 191023, Russia\\
Email: \href{mailto:lebed@pdmi.ras.ru}{\texttt{lebed@pdmi.ras.ru}}\par
\endgroup
\end{document}